\documentclass[11pt,a4paper]{article}

\usepackage{epsf,epsfig,amsfonts,amsgen,amsmath,amstext,amsbsy,amsopn,amsthm,amssymb,lineno}
\usepackage{color}
\usepackage{cite}
\usepackage{subfig}
\usepackage{float}
\usepackage{needspace}
\usepackage{bm}
\usepackage{graphicx,tikz}
\usepackage[colorlinks=true,citecolor=black,linkcolor=black,urlcolor=black,hypertexnames=false]{hyperref}

\newcommand{\arxiv}[1]{\href{https://arxiv.org/abs/#1}{\texttt{arXiv:\detokenize{#1}}}}

\newtheorem{theorem}{Theorem}[section]
\newtheorem{lemma}{Lemma}[section]
\newtheorem{cor}{Corollary}[section]
\newtheorem{remark}{Remark}[section]
\newtheorem{claim}{Claim}[section]

\makeatletter
\renewenvironment{proof}[1][\proofname]{\par
  \pushQED{\qed}%
  \normalfont\topsep6\p@\@plus6\p@\relax
  \trivlist
  \item[\hskip\labelsep\bfseries #1\@addpunct{.}]\ignorespaces
}{\popQED\endtrivlist\@endpefalse}
\makeatother

\tikzstyle{vertex}=[circle, draw, inner sep=0pt, minimum size=3pt]

\numberwithin{equation}{section}
\allowdisplaybreaks

\makeatletter
\renewcommand{\fnum@figure}{Figure\thefigure}
\makeatother

\begin{document}
\title
{\bf\Large Signless Laplacian spectral conditions for rainbow $k$-factors in a collection of bipartite graphs\thanks{Supported by the National Natural Science Foundation of China (Nos.~12301456, 12471334), the Support Program for Outstanding Young Talents in Shaanxi Universities (No. 202120009), the Graduate Research and Innovation Project of Yan'an University (YKY2026033), and the Doctoral Research Foundation of Yan'an University (No. YDBK2021-03).}
}

\date{}
\author{
\small Zhiwei Guo\thanks{Corresponding author.\newline
\small E-mail addresses: zhiweiguo@yau.edu.cn (Z.W. Guo), nanxipan@163.com
\small (N.X.Pan), nwlily@yau.edu.cn (L. Li), yychenmath@163.com (Y.Y. Chen).}, \small \quad Nanxi Pan, \quad Li Li, \quad Yangyang Chen\\[2mm]
\small School of Mathematics and Computer Science, Yan'an University,\\
\small Yan'an, Shaanxi 716000, P.R.~China\\[0.3cm]}
\maketitle

\begin{abstract}
Let ${\cal G}=\{G_1,\ldots,G_m\}$ be a collection of (not necessarily distinct) bipartite graphs on the same vertex bipartition $(X,Y)$ with $|X|=|Y|=n$. We say that ${\cal G}$ admits a rainbow $k$-factor if there exists a $k$-regular spanning subgraph $F$ on the vertex bipartition $(X,Y)$ such that any two edges of $F$ are from distinct members of ${\cal G}$. Denote by $q(G)$ the signless Laplacian spectral radius of a graph $G$. For $2\le k\le n$, let $A_{n,k}$ be a graph obtained from $K_{n,n}$ by deleting $n-k+1$ edges incident with one vertex, and set $\theta_{n,k}=\bigl(2n+k-2+\sqrt{(2n-k)^2+4(k-1)}\bigr)/2$. In this paper, we first prove that if $q(G_i)\ge\theta_{n,k}$ for each $i\in\{1,2,\ldots, m\}$, where $m\ge kn$, then ${\cal G}$ admits a rainbow $k$-factor unless all members are the same labeled copy of $A_{n,k}$, and show that this condition is the best possible. We then show that if ${\cal G}$ admits no rainbow $t$-factor, where $2\le t\le n$ and $m\ge tn$, then the $tn$-th largest of $q(G_1),\ldots,q(G_m)$ is at most $\theta_{n,t}$, and characterize the equality case, and further show that the rainbow factor number of ${\cal G}$ is $t-1$. The rainbow factor number of ${\cal G}$ is the largest integer $k$ for which ${\cal G}$ admits a rainbow $k$-factor. We further establish a sharp lower bound for the rainbow factor number of ${\cal G}$, and characterize the equality case. For a single balanced bipartite graph, we derive a analogous factor-number bound and a spectral condition for $k$-factors along with the corresponding equality characterizations.
\medskip

\end{abstract}

\section{Introduction}
All graphs considered here are finite, simple and undirected. We use the terminology and notation of Bondy and Murty \cite{Bondy}.

For a graph $G$, write $V(G)$ and $E(G)$ for the sets of vertices and edges of $G$, respectively, and let $v(G)=|V(G)|$ and $e(G)=|E(G)|$. For a vertex $v\in V(G)$, we set $N_G(v)=\{u\in V(G)\mid uv\in E(G)\}$ and $N_G[v]=N_G(v)\cup \{v\}$, and we denote by $d_G(v)=|N_G(v)|$ the degree of $v$ in $G$. If vertices $x$ and $y$ are joined by an edge $e$ in $G$, then let $e=\{x,y\}$. We denote by $G[X,Y]$ a bipartite graph $G$ with vertex bipartition $(X,Y)$. Let $K_{a,b}$ be the complete bipartite graph on vertex bipartition $(X, Y)$ with $|X|=a$ and $|Y|=b$. The \emph{quasi-complement} of a bipartite graph $G[X,Y]$ is defined as a graph $\bar{G}$, where $V(\bar{G})=V(G[X,Y])$ and for each $x\in X$ and $y\in Y$, $xy\in E(\bar{G})$ if and only if $xy \notin E(G)$. For two bipartite graphs $G_1[X_1,Y_1]$ and $G_2[X_2, Y_2]$ , we write ${G_1} \cong {G_2}$ if ${G_1}$ and ${G_2}$ are isomorphic, i.e., there exists a bijection $f:V(G_1) \to V(G_2)$ such that $uv \in E(G_1)$ if and only if $f(u)f(v) \in E(G_2)$. In particular, we write ${G_1}={G_2}$, if $V(G_1)=V(G_2)$ and $E(G_1)=E(G_2)$. We define the \emph{union} ${G_1} \cup {G_2}$ of two graphs ${G_1}$ and ${G_2}$ as a graph with vertex set ${V({G_1})} \cup {V({G_2})}$ and edge set ${E({G_1})} \cup {E({G_2})}$, and we define the \emph{join} ${G_1} \vee {G_2}$ of two disjoint bipartite graphs ${G_1}$ and ${G_2}$ as a graph with vertex set ${V({G_1})} \cup {V({G_2})}$ and edge set consisting of $E({G_1})$, $E({G_2})$ and all the possible edges between ${X_1}$ and ${Y_2}$, ${Y_1}$ and ${X_2}$. For positive integers $n$, $a$ and $b$, denote by $[n]$ and $[a,b]$ the sets $\{{1, \ldots ,n}\}$ and $\{{a,\ldots ,b}\}$, respectively.

The \emph{adjacency matrix} of a graph $G$ is defined to be $A(G)=( a_{ij})_{n \times n}$, where ${a_{i,j}}=1$ if and only if $ij\in E(G)$ and ${a_{i,j}}=0$ otherwise. We define the \emph{eigenvalues} of a graph $G$ as the eigenvalues of the adjacency matrix $A(G)$ of $G$. The \emph{adjacency spectral radius} $\rho (G)$ of a graph $G$ is the maximum of eigenvalues of $A(G)$. The \emph{signless Laplacian matrix} of a graph $G$ refers to $Q(G)=D(G)+A(G)$, where $D(G)=diag({{d_1}, \ldots ,{d_n}})$ denotes the diagonal matrix of the degrees of $V(G)$ and $A(G)$ denotes the adjacency matrix of $G$. The \emph{signless Laplacian spectral radius} (also known as the $Q$-spectral radius) $q(G)$ of a graph $G$ is defined as the maximum eigenvalue of $Q(G)$.

We use ${\cal G}=\{{G_1}, \ldots, {G_m}\}$ to denote a collection of not necessarily distinct graphs on the same vertex set $V=[n]$. For a collection ${\cal G}=\{ {G_1}, \ldots ,{G_m}\}$ of graphs, a graph $F$ is \emph{rainbow} if any two edges of $F$ are from distinct graphs of the collection. A \emph{$k$-factor} is a spanning $k$-regular subgraph. For a collection ${\cal G}$ of $m$ graphs on a common balanced bipartition $(X,Y)$ with $|X|=|Y|=n$, let $\operatorname{rf}({\cal G})$ be the largest $r\in\{0, \ldots, n\}$ for which ${\cal G}$ has a rainbow $r$-factor. Since a $k$-factor has $kn$ edges, a necessary condition for a rainbow $k$-factor is $m\ge kn$ and hence $\operatorname{rf}({\cal G})\le\min\{n,\lfloor m/n\rfloor\}$.

The existence of rainbow structures in a collection of graphs has been extensively studied. On the one hand, there are some degree conditions and edge conditions for the existence of rainbow structures in a collection of graphs. For more results, we refer the readers to the survey \cite{Sun}. On the other hand, there are also spectral conditions for the existence of rainbow structures in a collection of graphs. Guo et al. \cite{Guo} established adjacency spectral conditions for the existence of rainbow matchings in a collection of graphs. Subsequently, He et al. \cite{He} established adjacency spectral conditions for the existence of rainbow Hamilton paths and rainbow linear forests in a collection of graphs. Later, Zhang et al. \cite{Y.Zhang} established adjacency spectral conditions and signless Laplacian spectral conditions for the existence of rainbow Hamilton cycles in a collection of graphs. Zhang et al. \cite{X.Zhang} and Wang et al. \cite{Wang} independently established signless Laplacian spectral conditions for the existence of rainbow matchings and Hamilton paths in a collection of graphs. Zhang et al. \cite{L.Zhang} obtained adjacency spectral conditions for the existence of rainbow $k$-factors in a collection of graphs, where the $k$-factor of a graph $G$ is a spanning subgraph $H$ of $G$ such that $d_H(v)=k$ for each $v\in V(G)$.  Guo et al. \cite{Guo-Pan} established signless Laplacian spectral conditions for the existence of rainbow $k$-factors in a collection of graphs.

Recently, spectral conditions for the existence of rainbow structures in a collection of bipartite graphs have also been studied. In 2024, Shi et al. \cite{Shi} obtained adjacency spectral conditions for the existence of rainbow matchings in a collection of bipartite graphs. Later, Guo et al. \cite{Guo-Pan2} proved the existence of rainbow matchings in a collection of bipartite graphs under signless Laplacian spectral conditions. Chen et al. \cite{Chen1} established adjacency spectral conditions for the existence of rainbow Hamilton paths and cycles in a collection of bipartite graphs. Chen et al. \cite{Chen2} further proved adjacency spectral conditions for the existence of rainbow $k$-factors in a collection of bipartite graphs. In fact, a rainbow perfect matching and a rainbow Hamilton cycle can be viewed as special rainbow $k$-factors when $k=1$ and $k=2$. Since these parameters arise from different matrices, the corresponding thresholds are not directly comparable.

In this paper, we prove the best possible signless Laplacian condition for a rainbow $k$-factor in a collection of balanced bipartite graphs. We also determine a sharp upper bound for the $tn$-th largest signless Laplacian spectral when no rainbow $t$-factor exists, and characterize the equality case. These results yield a lower bound for the rainbow factor number and the best possible condition for the existence of a $k$-factor for a single graph.

\section{Main results}\label{sec:main}

For positive integers $k$ and $n$ with $2\le k\le n$, let $A_{n,k}$ be a graph obtained from $K_{n,n}$ by deleting $n-k+1$ edges incident with one vertex, and set $\theta_{n,k}=\bigl(2n+k-2+\sqrt{(2n-k)^2+4(k-1)}\bigr)/2$. The following Figure~\ref{figure1.4b} shows $A_{n,k}$ with deficient vertex $c=v_n'$. The edges $v_kc,\ldots,v_nc$ are absent, and the thin edge segments represent complete bipartite subgraphs.

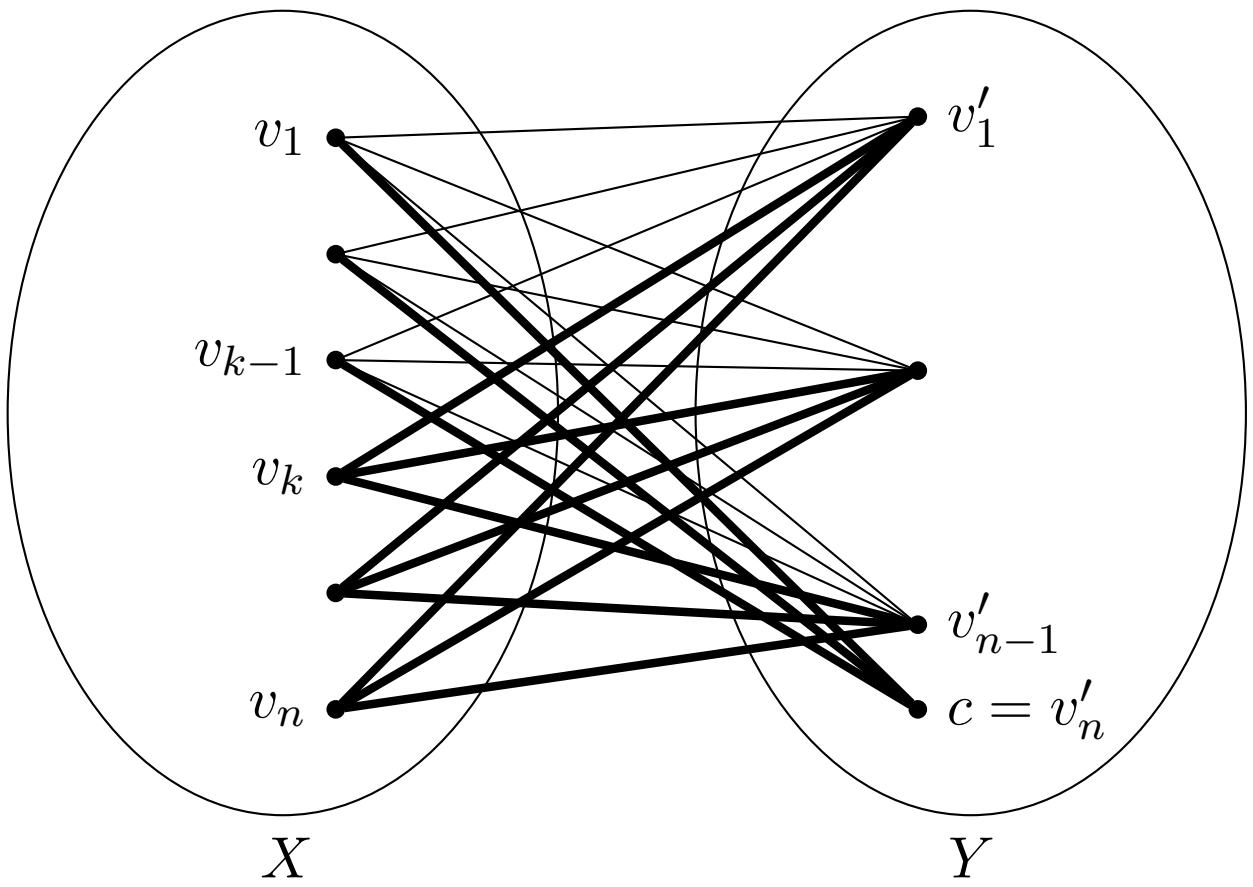
\begin{figure}[H]
\begin{center}
\begin{tikzpicture}[scale=0.7,auto,swap]
\tikzstyle{blackvertex}=[circle,draw=black,fill=black]
  \node[label=left: $v_1$,blackvertex,scale=0.3] (a1) at (-4.0,5.6) {};
  \node[blackvertex,scale=0.3] (a2) at (-4.0,4.5) {};
  \node[label=left: $v_{k-1}$,blackvertex,scale=0.3] (a3) at (-4.0,3.5) {};
 \node[label=left: $v_{k}$,blackvertex,scale=0.3] (a4) at (-4.0,2.4) {};
 \node[blackvertex,scale=0.3] (a5) at (-4.0,1.3) {};
 \node[label=left: $v_n$,blackvertex,scale=0.3] (a6) at (-4.0,0.2) {};

 \node[label=right: $v_1'$,blackvertex,scale=0.3] (a7) at (1.5,5.8) {};
 \node[blackvertex,scale=0.3] (a8) at (1.5,3.4) {};
 \node[label=right: $v_{n-1}'$,blackvertex,scale=0.3] (a9) at (1.5,1.0) {};
 \node[label=right: {$c=v_n'$},blackvertex,scale=0.3] (a10) at (1.5,0.2) {};

 \node [label=right: {$X$}] at (-5.1,-1.2) {};
 \node [label=right: {$Y$}] at (1.4,-1.2) {};
 \draw  (-4.5,3) ellipse (2.6 and 3.8);
 \draw  (2,3) ellipse (2.6 and 3.8);
 \draw [black,thin] (a1) -- (a7);
 \draw [black,thin] (a1) -- (a8);
 \draw [black,thin] (a1) -- (a9);
 \draw [black,ultra thick] (a1) -- (a10);
 \draw [black,thin] (a2) -- (a7);
 \draw [black,thin] (a2) -- (a8);
 \draw [black,thin] (a2) -- (a9);
 \draw [black,ultra thick] (a2) -- (a10);
 \draw [black,thin] (a3) -- (a7);
 \draw [black,thin] (a3) -- (a8);
 \draw [black,thin] (a3) -- (a9);
 \draw [black,ultra thick] (a3) -- (a10);
 \draw [black,ultra thick] (a4) -- (a7);
 \draw [black,ultra thick] (a4) -- (a8);
 \draw [black,ultra thick] (a4) -- (a9);
 \draw [black,ultra thick] (a5) -- (a7);
 \draw [black,ultra thick] (a5) -- (a8);
 \draw [black,ultra thick] (a5) -- (a9);
 \draw [black,ultra thick] (a6) -- (a7);
 \draw [black,ultra thick] (a6) -- (a8);
 \draw [black,ultra thick] (a6) -- (a9);
\end{tikzpicture}
\caption{The extremal graph $A_{n,k}$.}
\label{figure1.4b}
\end{center}
\end{figure}

We begin with the sharp threshold for a rainbow $k$-factor.
\Needspace{9\baselineskip}
\begin{theorem}\label{Thm1b}
Let $n,k,m$ be integers with $n\ge2$, $2\le k\le n$ and $m\ge kn$, and let ${\cal G}=\{G_1,\ldots,G_m\}$ be a collection of bipartite graphs on a common bipartition $(X,Y)$ with $|X|=|Y|=n$. If $q(G_i)\ge\theta_{n,k}$ for each $i\in[m]$, then either ${\cal G}$ admits a rainbow $k$-factor or there is a labeled copy $H$ of $A_{n,k}$ such that $G_i=H$ for each $i\in[m]$.
\end{theorem}

\begin{remark}
The threshold is sharp. Indeed, $A_{n,k}$ has no $k$-factor, since its deficient vertex has degree $k-1$, and Lemma~\ref{lem:threshold} gives $q(A_{n,k})=\theta_{n,k}$.
\end{remark}

We next consider the $tn$-th largest signless Laplacian spectral radius. Let $n,t,m$ be integers with $n\ge2$, $2\le t\le n$, and $m\ge tn$, and let ${\cal G}=\{G_1,\ldots,G_m\}$ be a collection of bipartite graphs on a common bipartition $(X,Y)$, where $|X|=|Y|=n$. For $i\in[m]$, let $q_i^{\downarrow}({\cal G})$ be the $i$-th largest of $q(G_1),\ldots,q(G_m)$, so that $q_1^{\downarrow}({\cal G})\ge\cdots\ge q_m^{\downarrow}({\cal G})$.
The next theorem gives a sharp upper bound for $q_{tn}^{\downarrow}({\cal G})$ when no rainbow $t$-factor exists, and determines the equality case.

\Needspace{8\baselineskip}
\begin{theorem}\label{thm:level}
Let $n,t,m$ be integers with $n\ge2$, $2\le t\le n$, and $m\ge tn$, and let ${\cal G}=\{G_1,\ldots,G_m\}$ be a collection of bipartite graphs on a common bipartition $(X,Y)$, with $|X|=|Y|=n$. If ${\cal G}$ has no rainbow $t$-factor, then $q_{tn}^{\downarrow}({\cal G})\le\theta_{n,t}$. Equality holds if and only if there is a labeled copy $H$ of $A_{n,t}$ such that every $G_i$ is a spanning subgraph of $H$ and at least $tn$ members equal $H$. In this case, $\operatorname{rf}({\cal G})=t-1$.
\end{theorem}

The preceding theorem yields a lower bound for the rainbow factor number. Let $n,m$ be integers with $n\ge2$ and $m\ge n$, and put $s=\min\{n,\lfloor m/n\rfloor\}$.
For a collection ${\cal G}$ of $m$ bipartite graphs on a common balanced bipartition with $n$ vertices in each part, define
\[
T({\cal G})=\max\bigl(\{1\}\cup\{t\in\mathbb Z:2\le t\le s,\ q_{tn}^{\downarrow}({\cal G})\ge\theta_{n,t}\}\bigr).
\]
By definition, $1\le T({\cal G})\le s$. The next theorem gives the corresponding lower bound and its equality condition.

\Needspace{13\baselineskip}
\begin{theorem}\label{thm:rfnumber}
Let $n,m$ be integers with $n\ge2$ and $m\ge n$, and let ${\cal G}=\{G_1,\ldots,G_m\}$ be a collection of bipartite graphs on a common bipartition $(X,Y)$, with $|X|=|Y|=n$. Put $T=T({\cal G})$. Then $\operatorname{rf}({\cal G})\ge T-1$. If $T\ge2$, equality holds if and only if there is a labeled copy $H$ of $A_{n,T}$ such that every member is a spanning subgraph of $H$ and at least $Tn$ members equal $H$.
\end{theorem}

\Needspace{10\baselineskip}
If every member of the collection is a copy of one graph $G$, the preceding theorem gives the following corollary.

\begin{cor}\label{cor:single}
Let $n\ge2$ be an integer, and let $G$ be a bipartite graph with bipartition $(X,Y)$, where $|X|=|Y|=n$. Put
\[
T_G=\max\bigl(\{1\}\cup\{t\in\mathbb Z:2\le t\le n,\ q(G)\ge\theta_{n,t}\}\bigr).
\]
Then $\operatorname{fac}(G)\ge T_G-1$. If $T_G\ge2$, equality holds if and only if $G\cong A_{n,T_G}$.
\end{cor}

For a single graph, the fixed-degree version takes the following form.

\begin{cor}\label{cor:fixedk}
Let $n,k$ be integers with $n\ge2$ and $2\le k\le n$, and let $G$ be a bipartite graph with bipartition $(X,Y)$, where $|X|=|Y|=n$. If $G$ has no $k$-factor, then $q(G)\le\theta_{n,k}$, with equality if and only if $G\cong A_{n,k}$.
\end{cor}

\section{Preliminaries}

Write $e(G)=|E(G)|$, $d_G(v)$, $N_G(v)$, and $\delta(G)$ for the number of edges, the degree and neighborhood of a vertex $v$, and the minimum degree, respectively. Fix a total order on each part of a bipartite graph $G[X,Y]$. For distinct vertices $x,y$ in the same part, obtain $S_{xy}(G)$ by replacing each edge $yz$ for which $xz\notin E(G)$ by $xz$. When $x<y$, call $S_{xy}(G)$ a \emph{compression}; $S_{yx}(G)$ is the reverse shift. Both operations preserve the bipartition and the number of edges.

For $u\in X$ and $v\in Y$, let $r_X(u)$ and $r_Y(v)$ be their ranks in the chosen orders, and define
$\Phi(G)=\sum_{uv\in E(G)}(r_X(u)+r_Y(v))$.
Every nontrivial compression decreases $\Phi(G)$. Thus repeated compressions terminate at a \emph{shifted} graph, that is, a graph fixed by every compression $S_{xy}$ with $x<y$ in the same part.

For an indexed collection ${\cal G}=\{G_1,\ldots,G_m\}$, write $S_{xy}({\cal G})=\{S_{xy}(G_1),\ldots,S_{xy}(G_m)\}$. Apply each compression to every member. Since $\sum_{i=1}^m\Phi(G_i)$ decreases at every nontrivial step, the process terminates with a collection in which every member is shifted.

We first record the monotonicity of the $Q$-index under compression; this is the bipartite form of Kelmans' operation \cite[Theorem~2.12]{Li-Ning}.

\begin{lemma}\label{lemma1b}
Let $G$ be a bipartite graph with a fixed order on each part, and let $x<y$ lie in one part. Then $q(S_{xy}(G))\ge q(G)$.
\end{lemma}
\begin{proof}
Choose a nonnegative unit eigenvector $\mathbf z$ of $Q(G)$ for $q(G)$, and put $A=N_G(y)\setminus N_G(x)$ and $B=N_G(x)\setminus N_G(y)$. For every graph $J$,
$\mathbf z^{\rm T}Q(J)\mathbf z=\sum_{uv\in E(J)}(z_u+z_v)^2$.
If $z_x\ge z_y$, then
\[
\begin{aligned}
\mathbf z^{\rm T}Q(S_{xy}(G))\mathbf z
-\mathbf z^{\rm T}Q(G)\mathbf z
&=\sum_{w\in A}\bigl[(z_x+z_w)^2-(z_y+z_w)^2\bigr]\\
&\ge0.
\end{aligned}
\]
The Rayleigh principle gives $q(S_{xy}(G))\ge q(G)$. If $z_x<z_y$, the same calculation applied to $S_{yx}(G)$, with $B$ in place of $A$, gives $q(S_{yx}(G))\ge q(G)$. Interchanging $x$ and $y$ shows that $S_{xy}(G)\cong S_{yx}(G)$. Hence $q(S_{xy}(G))=q(S_{yx}(G))\ge q(G)$.
\end{proof}

For a connected graph, equality in the preceding inequality can occur only when the compression preserves the graph up to isomorphism.

\begin{lemma}\label{lemma2b}
Let $G$ be a connected bipartite graph, and let $x<y$ lie in the same part. If $S_{xy}(G)\not\cong G$, then $q(S_{xy}(G))>q(G)$.
\end{lemma}
\begin{proof}
Let $\mathbf z>0$ be a unit Perron vector of $Q(G)$, and put $A=N_G(y)\setminus N_G(x)$ and $B=N_G(x)\setminus N_G(y)$. Since $S_{xy}(G)\not\cong G$, we have $A\ne\emptyset$.

Suppose first that $z_x\ge z_y$. By Lemma~\ref{lemma1b}, the Rayleigh quotient of $\mathbf z$ for $Q(S_{xy}(G))$ is at least $q(G)$. If it is larger, the result follows. Otherwise, $A\ne\emptyset$ and $\mathbf z>0$ force $z_x=z_y$. But then
$\bigl([Q(S_{xy}(G))-Q(G)]\mathbf z\bigr)_x=\sum_{w\in A}(z_x+z_w)>0$.
Thus $\mathbf z$ is not an eigenvector of $Q(S_{xy}(G))$. Its Rayleigh quotient is $q(G)$, so equality of the two spectral radii would make it a largest-eigenvalue eigenvector of $Q(S_{xy}(G))$, a contradiction.

Suppose now that $z_x<z_y$. Then $B\ne\emptyset$, since otherwise interchanging $x$ and $y$ would show that $S_{xy}(G)\cong G$. For the reverse shift, the Rayleigh quotient increases by
$\sum_{w\in B}[(z_y+z_w)^2-(z_x+z_w)^2]>0$.
Thus $q(S_{yx}(G))>q(G)$, and $S_{xy}(G)\cong S_{yx}(G)$ gives the result.
\end{proof}

The neighborhoods in a shifted bipartite graph are nested, as the next lemma shows.

\begin{lemma}\label{lem:ferrers}
Let $H$ be a shifted bipartite graph with parts $X=[n]$ and $Y=[n+1,2n]$. If $xy\in E(H)$, then $x'y'\in E(H)$ for all $x'\in X$ and $y'\in Y$ with $x'\le x$ and $y'\le y$.
\end{lemma}
\begin{proof}
By shiftedness, $x'y\in E(H)$ whenever $x'\le x$. Applying shiftedness in the other part gives $x'y'\in E(H)$ whenever $y'\le y$.
\end{proof}

We next show that a rainbow $k$-factor in a compressed collection can be transferred to the original collection.

\begin{lemma}\label{lemma4b}
Let $n,k$ be integers with $n\ge2$ and $2\le k\le n$, and let ${\cal G}=\{G_1,\ldots,G_{kn}\}$ be a collection of bipartite graphs on a common bipartition $(X,Y)$, where $|X|=|Y|=n$. If $x<y$ lie in one part and $S_{xy}({\cal G})$ has a rainbow $k$-factor, then so does ${\cal G}$. Consequently, no finite sequence of common compressions can create a rainbow $k$-factor in a collection that originally has none.
\end{lemma}
\begin{proof}
Let $F$ be a rainbow $k$-factor of $S_{xy}({\cal G})$, and let $\phi_0:E(F)\to[kn]$ be its bijective coloring. Call an edge $e$ incorrectly colored if $e\notin E(G_{\phi_0(e)})$. By the definition of compression, each incorrectly colored edge has the form $xz$, where $yz\in E(G_{\phi_0(xz)})$ and $xz\notin E(G_{\phi_0(xz)})$. In particular, no incorrectly colored edge is incident with $y$.

First consider an incorrectly colored edge $xz$ for which $yz\in E(F)$. Put $i=\phi_0(xz)$ and $j=\phi_0(yz)$. Since $yz\in E(S_{xy}(G_j))$, the shift rule gives $xz,yz\in E(G_j)$; also $yz\in E(G_i)$. We may therefore interchange the colors of $xz$ and $yz$. These interchanges are pairwise disjoint, since distinct edges at $x$ have distinct opposite endpoints and no incorrectly colored edge is incident with $y$. They preserve the bijective coloring and introduce no incorrectly colored edge. Denote the resulting coloring by $\phi_1$.

Every incorrectly colored edge that remains has the form $xz$, with $z\in A:=N_F(x)\setminus N_F(y)$. Put $B:=N_F(y)\setminus N_F(x)$. Since $F$ is $k$-regular, $|A|=|B|$. Let $Z\subseteq A$ index the remaining incorrectly colored edges. As $|Z|\le|A|=|B|$, choose an injection $\psi:Z\to B$. For each $z\in Z$, put $w=\psi(z)$, $i=\phi_1(xz)$, and $j=\phi_1(yw)$. Then $yz\in E(G_i)$. Also $yw\in E(S_{xy}(G_j))$, so $xw\in E(G_j)$; and $xw\notin E(F)$, since $w\in B$.

For each $z\in Z$, replace $xz,yw$ by $yz,xw$, assigning colors $i,j$ to the new edges, respectively. These $2$-switches are compatible: $Z\subseteq A$, $\psi(Z)\subseteq B$, $A\cap B=\emptyset$, and $\psi$ is injective. Hence the deleted edges are distinct, the added edges are distinct, and none of the added edges belongs to $F$. Each switch preserves all degrees, and each new edge belongs to its assigned graph. The resulting graph is a simple $k$-factor with a bijective coloring, and hence is a rainbow $k$-factor of ${\cal G}$.
\end{proof}

We use equitable partitions to compute the $Q$-indices of the extremal graphs. Let $M$ be a symmetric matrix indexed by a finite set, and let $\Pi=\{V_1,\ldots,V_r\}$ be a partition of that set. The partition is \emph{equitable} if every block $M_{ij}$, with rows indexed by $V_i$ and columns by $V_j$, has a constant row sum $b_{ij}$. The matrix $M/\Pi=(b_{ij})_{r\times r}$ is the quotient matrix. If $P$ is the cell-characteristic matrix, then $MP=P(M/\Pi)$; see Godsil and Royle \cite[Section~9.3]{Godsil}.

For a connected graph, the quotient matrix of an equitable partition of $Q(G)$ has the same spectral radius as $Q(G)$.

\begin{lemma}\label{lemma5b}
Let $G$ be a connected graph, and let $\Pi$ be an equitable partition of $V(G)$ with respect to $Q(G)$. Then $q(G)=\rho(Q(G)/\Pi)$.
\end{lemma}
\begin{proof}
Put $R=Q(G)/\Pi$, and let $P$ be the cell-characteristic matrix. Since $G$ is connected, $R$ is irreducible. If $\mathbf y>0$ is a Perron vector of $R$, then equitability gives $Q(G)(P\mathbf y)=PR\mathbf y=\rho(R)P\mathbf y$. As $P\mathbf y>0$, the Perron--Frobenius theorem yields $\rho(R)=q(G)$.
\end{proof}

We also use the monotonicity of the $Q$-index under taking spanning subgraphs.

\begin{lemma}\label{lemma6b}
If $H$ is a spanning subgraph of $G$, then $q(H)\le q(G)$, with strict inequality when $G$ is connected and $H\ne G$.
\end{lemma}
\begin{proof}
Since $H$ is a spanning subgraph of $G$, $0\le Q(H)\le Q(G)$ entrywise. Perron--Frobenius monotonicity gives $q(H)\le q(G)$. If $G$ is connected and $H\ne G$, then $Q(G)$ is irreducible and $Q(H)\ne Q(G)$, so the inequality is strict.
\end{proof}

We now calculate $q(A_{n,k})$.

\begin{lemma}\label{lem:threshold}
Let $n,k$ be integers with $n\ge2$ and $2\le k\le n$. Then $q(A_{n,k})=\theta_{n,k}<2n$. If $n\ge3$, then $\theta_{n,2}<\theta_{n,3}<\cdots<\theta_{n,n}$.
\end{lemma}
\begin{proof}
Choose a labeled copy of $A_{n,k}$ whose deleted star is centered at $c\in Y$. Put $Y_2=\{c\}$, $Y_1=Y\setminus\{c\}$, $X_1=N_{A_{n,k}}(c)$, and $X_2=X\setminus X_1$. Thus $|X_1|=k-1$, $|X_2|=n-k+1$, $|Y_1|=n-1$, and $|Y_2|=1$. These four classes form an equitable partition of $Q(A_{n,k})$, with quotient matrix
\[
R_{n,k}=\begin{pmatrix}
n&0&n-1&1\\
0&n-1&n-1&0\\
k-1&n-k+1&n&0\\
k-1&0&0&k-1
\end{pmatrix}.
\]
A direct calculation gives
\[
\det(xI-R_{n,k})
=x(x-n)\bigl[x^2-(2n+k-2)x+2(n-1)(k-1)\bigr].
\]
Since $A_{n,k}$ is connected, Lemma~\ref{lemma5b} gives $q(A_{n,k})=\rho(R_{n,k})$. Moreover, $A_{n,k}$ contains $K_{n,n-1}\cup\overline{K_1}$ as a spanning subgraph. Lemma~\ref{lemma6b} therefore gives $q(A_{n,k})\ge2n-1>n$. Hence $q(A_{n,k})$ is the larger root of the quadratic factor, namely $\theta_{n,k}$.

For $2\le k<n$, choose the deleted stars with a common center. Then $A_{n,k}$ is a proper spanning subgraph of $A_{n,k+1}$, and Lemma~\ref{lemma6b} gives $\theta_{n,k}<\theta_{n,k+1}$. Finally, $A_{n,n}$ is a proper spanning subgraph of $K_{n,n}$, so $\theta_{n,n}<q(K_{n,n})=2n$.
\end{proof}

Equality in the spectral comparison forces the original graph to be extremal.

\begin{lemma}\label{lem:shift-rigidity}
Let $n,k$ be integers with $n\ge3$ and $2\le k<n$, and let $G$ be a bipartite graph on a bipartition $(X,Y)$, where $|X|=|Y|=n$. If $x<y$ lie in the same part, $q(G)\ge q(A_{n,k})$, and $S_{xy}(G)\cong A_{n,k}$, then $G\cong A_{n,k}$.
\end{lemma}
\begin{proof}
Compression preserves the number of edges, so $e(G)=e(A_{n,k})=n^2-n+k-1>n(n-1)$. A disconnected spanning subgraph of $K_{n,n}$ omits at least $n$ edges across the cut of any nonempty proper component. Indeed, if the component contains $a$ vertices of $X$ and $b$ vertices of $Y$, the number of edges across the cut is $a(n-b)+(n-a)b\ge n$. Thus every disconnected spanning subgraph of $K_{n,n}$ has at most $n(n-1)$ edges, and $G$ is connected.

By Lemma~\ref{lemma1b},
$q(A_{n,k})=q(S_{xy}(G))\ge q(G)\ge q(A_{n,k})$.
Equality holds throughout. Lemma~\ref{lemma2b} now gives $G\cong S_{xy}(G)\cong A_{n,k}$.
\end{proof}

The same conclusion holds after any finite sequence of compressions.

\begin{lemma}\label{lem:backward-rigidity}
Let $n,k,r$ be integers with $n\ge3$, $2\le k<n$, and $r\ge0$. Let $G=G^{(0)},\ldots,G^{(r)}=H$ be a sequence of compressions on a fixed ordered bipartition with $n$ vertices in each part, where $G^{(j+1)}=S_{x_jy_j}(G^{(j)})$ and $x_j<y_j$ lie in one part for $0\le j<r$. If $q(G)\ge q(A_{n,k})$ and $H\cong A_{n,k}$, then $G\cong A_{n,k}$.
\end{lemma}
\begin{proof}
Lemma~\ref{lemma1b} gives $q(G^{(j)})\ge q(G)\ge q(A_{n,k})$ for every $j$. Starting with $G^{(r)}=H$, apply Lemma~\ref{lem:shift-rigidity} successively to the compressions in reverse order. This gives $G^{(j)}\cong A_{n,k}$ for $j=r-1,\ldots,0$, and in particular $G\cong A_{n,k}$.
\end{proof}

Fix a $1$-factorization of $K_{n,n}$. Label its parts by $\{x_i:i\in\mathbb Z_n\}$ and $\{y_i:i\in\mathbb Z_n\}$, and put
\[
P_s=\{x_i y_{i+s}:i\in\mathbb Z_n\},\qquad s\in\mathbb Z_n,
\]
where subscripts are taken modulo $n$. The matchings $P_s$ form a $1$-factorization; in particular, distinct edges incident with one vertex lie in distinct matchings. If $H$ is a labeled copy of $A_{n,k}$ with deficient vertex $c$, and $0\le r\le k-1$, choose any $r$ distinct edges of $H$ incident with $c$. The union of the matchings containing these edges is an $r$-factor of $H$, since every other edge in these matchings avoids $c$ and hence belongs to $H$.

We first show that distinct labeled copies of $A_{n,k}$ contain a rainbow $k$-factor.

\begin{lemma}\label{lem:distinct-extremal}
Let $n,k$ be integers with $n\ge3$ and $2\le k<n$, and let ${\cal G}=\{G_1,\ldots,G_{kn}\}$ be a collection of bipartite graphs on a common bipartition $(X,Y)$, where $|X|=|Y|=n$. If every $G_i$ is a copy of $A_{n,k}$, but the members are not all equal as labeled graphs, then ${\cal G}$ has a rainbow $k$-factor.
\end{lemma}
\begin{proof}
Put $m=kn$, and let $c_i$ be the unique vertex of degree $k-1$ in $G_i$. Call $c_i$ the deficient vertex of $G_i$. Every edge missing from $G_i$ is incident with $c_i$, and $d_{G_i}(c_i)=k-1$.

\noindent\textbf{Case 1.} Suppose that every deficient vertex is the same vertex $c$. Since the graphs are not all equal, two of the neighborhoods $N_{G_i}(c)$ are distinct. Choose $k$ indices $i_1,\ldots,i_k$ so that both of these neighborhoods occur. Each neighborhood has size $k-1$. Thus, for every nonempty proper subset $J\subsetneq[k]$,
\[
\left|\bigcup_{j\in J}N_{G_{i_j}}(c)\right|\ge k-1\ge |J|,
\]
whereas the union for $J=[k]$ has at least $k$ vertices. Hall's theorem gives distinct vertices $v_1,\ldots,v_k$ such that $cv_j\in E(G_{i_j})$ for every $j\in[k]$. For each $j$, let $P_j$ be the matching in the fixed $1$-factorization that contains $cv_j$. These matchings are distinct, and their union $F=P_1\cup\cdots\cup P_k$ is a $k$-factor. Give $cv_j$ color $i_j$. Every other edge of $F$ avoids $c$, and so belongs to every member of ${\cal G}$. Assign these edges bijectively to the remaining $m-k$ colors. Then $F$ is a rainbow $k$-factor.

Suppose henceforth that at least two distinct deficient vertices occur. For each vertex $v$, put $t(v)=|\{i\in[m]:c_i=v\}|$.

\noindent\textbf{Case 2.} Suppose that $t(v)\le m-k$ for every vertex $v$. Let
$D=\bigcap_{i=1}^{m}(E(K_{n,n})\setminus E(G_i))$
be the set of edges omitted by every member. Choose $a,b\in[m]$ with $c_a\ne c_b$. Since the missing edges of $G_a$ and $G_b$ are incident with distinct deficient vertices, $|D|\le1$. Choose $k$ matchings from the fixed $1$-factorization whose union $F$ avoids $D$. This is possible: if $D=\emptyset$, choose any $k$ matchings; otherwise, the unique edge of $D$ lies in one matching, and $k\le n-1$ of the other $n-1$ matchings can be chosen.

Form the incidence graph $\Gamma$ whose parts are the $m$ colors and the $m$ edges of $F$, with color $i$ adjacent to edge $e$ when $e\in E(G_i)$. At most the $k$ edges of $F$ incident with $c_i$ are missing from $G_i$, so every color has degree at least $m-k$ in $\Gamma$. Let $S$ be a nonempty set of colors. If $|S|\le m-k$, then $|N_\Gamma(S)|\ge m-k\ge|S|$. If $m-k<|S|<m$, the assumption on $t(v)$ ensures that two colors in $S$ have distinct deficient vertices. Their missing-edge sets have at most one edge in common. Hence at most one edge of $F$ is absent from every graph indexed by $S$, and $|N_\Gamma(S)|\ge m-1\ge|S|$. For $S=[m]$, the choice $F\cap D=\emptyset$ gives $N_\Gamma(S)=E(F)$. Hall's theorem therefore gives a bijection between the colors and the edges of $F$, so $F$ is a rainbow $k$-factor.

\noindent\textbf{Case 3.} Suppose that $t(c)>m-k$ for some deficient vertex $c$. Put $h=m-t(c)$ and $r=k-h$. Since another deficient vertex occurs, $h\ge1$; and $t(c)>m-k$ gives $h<k$. Thus $1\le h,r\le k-1$. Select the $h$ colors whose deficient vertices differ from $c$, together with $r$ colors whose deficient vertex is $c$. For each selected color $i$, put $L_i=\{v:cv\in E(G_i)\}$. If $c_i=c$, then $|L_i|=k-1$. Otherwise $c$ is not the deficient vertex of $G_i$, and $|L_i|\ge n-1\ge k$. Let $J$ be a nonempty set of selected colors. If $J$ contains a color whose deficient vertex differs from $c$, then $\bigcup_{j\in J}L_j$ has at least $k\ge|J|$ vertices. Otherwise, $|J|\le r\le k-1$, and this union has at least $k-1\ge|J|$ vertices. Hall's theorem gives distinct representatives $v_i\in L_i$ for the $k$ selected colors.

For each selected color $i$, take the matching in the fixed $1$-factorization that contains $cv_i$, and let $F$ be the union of these $k$ matchings. Assign color $i$ to $cv_i$. The remaining $m-k$ colors are precisely the remaining graphs whose deficient vertex is $c$. Every other edge of $F$ avoids $c$, so it belongs to all these graphs. Assign these edges bijectively to the remaining colors. This gives a rainbow $k$-factor.

The three cases are exhaustive, and the lemma follows.
\end{proof}

We next compare $A_{n,k}$ with a shifted graph in which an interior edge of its Ferrers boundary is absent.

\begin{lemma}\label{lem:spectral-gap}
Let $n,k,p$ be integers with $2\le k<p<n$, and let $B_{n,k,p}$ be the bipartite join of $K_{p-1,n+k-p-1}$ and $\overline{K_{n-p+1,p-k+1}}$. Then
\[
q(B_{n,k,p})=
\frac{2n+k-2+\sqrt{(2n-k)^2+4(k-1)-8(p-k)(n-p)}}{2}
<\theta_{n,k}=q(A_{n,k}).
\]
\end{lemma}
\begin{proof}
Write $X=X_1\cup X_2$ and $Y=Y_1\cup Y_2$, where $X_1,Y_1$ are the parts of the complete bipartite graph and $X_2,Y_2$ are the parts of the empty bipartite graph in the definition of $B_{n,k,p}$. Their sizes are $|X_1|=p-1$, $|X_2|=n-p+1$, $|Y_1|=n+k-p-1$, and $|Y_2|=p-k+1$. These four classes form an equitable partition of $Q(B_{n,k,p})$, with quotient matrix
\[
R_{n,k,p}=\begin{pmatrix}
n&0&n+k-p-1&p-k+1\\
0&n+k-p-1&n+k-p-1&0\\
p-1&n-p+1&n&0\\
p-1&0&0&p-1
\end{pmatrix}.
\]
Its characteristic polynomial is
\[
\det(xI-R_{n,k,p})
=x(x-n)\left[x^2-(2n+k-2)x+2(p-1)(n+k-p-1)\right].
\]
The graph $B_{n,k,p}$ is connected: $X_1$ and $Y_1$ are nonempty, and every vertex outside these classes has a neighbor in the opposite class. Moreover, $B_{n,k,p}$ contains $K_{p-1,n}\cup\overline{K_{n-p+1}}$ as a spanning subgraph. Lemma~\ref{lemma6b} gives $q(B_{n,k,p})\ge n+p-1>n$. Hence Lemma~\ref{lemma5b} shows that $q(B_{n,k,p})$ is the larger root of the quadratic factor.

The identity
$2(p-1)(n+k-p-1)=2(k-1)(n-1)+2(p-k)(n-p)$
shows that the discriminant of this factor is
$(2n-k)^2+4(k-1)-8(p-k)(n-p)$.
Since $k<p<n$, we have $(p-k)(n-p)>0$. The discriminant is therefore smaller than that of the quadratic factor for $A_{n,k}$, while the coefficient of $x$ is the same. Thus the larger root is smaller than $\theta_{n,k}=q(A_{n,k})$.
\end{proof}

We now determine the structure of a shifted collection whose members all meet the spectral threshold but which has no rainbow $k$-factor.

\begin{lemma}\label{lem:shifted-extremal}
Let $n,k$ be integers with $n\ge3$ and $2\le k<n$, and let ${\cal H}=\{H_1,\ldots,H_{kn}\}$ be a collection of shifted bipartite graphs on a common ordered bipartition $(X,Y)$, with $|X|=|Y|=n$. If $q(H_i)\ge q(A_{n,k})$ for every $i\in[kn]$ and ${\cal H}$ has no rainbow $k$-factor, then all members of ${\cal H}$ are the same labeled copy of $A_{n,k}$.
\end{lemma}

\begin{proof}
Identify the ordered parts with $X=[n]$ and $Y=[n+1,2n]$, and put $e_j=\{j,2n+k-j\}$ for $k\le j\le n$.

We first show that every interior edge of the Ferrers boundary is present.

\begin{claim}\label{claim3.4.1d}
For every $i\in[kn]$ and every integer $j$ with $k+1\le j\le n-1$, $e_j\in E(H_i)$.
\end{claim}
\begin{proof}
Suppose that $e_p\notin E(H_i)$ for some $k+1\le p\le n-1$. Lemma~\ref{lem:ferrers} then shows that no edge of $H_i$ joins $[p,n]$ to $[2n+k-p,2n]$. Put $X_1=[p-1]$, $X_2=[p,n]$, $Y_1=[n+1,2n+k-p-1]$, and $Y_2=[2n+k-p,2n]$. Then $H_i\subseteq B_{n,k,p}$. Lemmas~\ref{lemma6b} and~\ref{lem:spectral-gap} give $q(H_i)\le q(B_{n,k,p})<q(A_{n,k})$, contrary to the hypothesis.
\end{proof}

The case $k=n-1$ requires one further boundary edge.

\begin{claim}\label{claim:corner}
If $k=n-1$, then $\{n-1,2n-1\}\in E(H_i)$ for every $i\in[kn]$.
\end{claim}
\begin{proof}
Suppose that $\{n-1,2n-1\}\notin E(H_i)$. By Lemma~\ref{lem:ferrers}, the entire $2\times2$ block on $\{n-1,n\}\times\{2n-1,2n\}$ is empty. Thus $H_i$ is a proper spanning subgraph of the labeled copy of $A_{n,n-1}$ whose missing edges are $\{n,2n-1\}$ and $\{n,2n\}$. This copy is connected, so Lemma~\ref{lemma6b} gives $q(H_i)<q(A_{n,n-1})$, contrary to the hypothesis.
\end{proof}

The spectral hypothesis also bounds the degrees of the last vertices in the two parts.

\begin{claim}\label{claim:min-degree}
Every member $H_i$ has minimum degree at least $k-1$.
\end{claim}
\begin{proof}
By Lemma~\ref{lem:ferrers}, the minimum degree in each part is attained at its last vertex, $n$ or $2n$. Suppose that $d_{H_i}(n)<k-1$. Shiftedness then gives $N_{H_i}(n)\subsetneq[n+1,n+k-1]$. Hence $H_i$ is a proper spanning subgraph of the labeled copy of $A_{n,k}$ centered at $n$, whose deficient vertex has neighborhood $[n+1,n+k-1]$. Lemma~\ref{lemma6b} gives $q(H_i)<q(A_{n,k})$, a contradiction. The argument for $d_{H_i}(2n)<k-1$ is symmetric.
\end{proof}

Put $I_X=\{i:d_{H_i}(n)\ge k\}$ and $I_Y=\{i:d_{H_i}(2n)\ge k\}$. We next show that the two last vertices cannot have degree at least $k$ in different members.

\begin{claim}\label{claim:no-cross}
Any $a\in I_X$ and $b\in I_Y$ are equal.
\end{claim}
\begin{proof}
Suppose, to the contrary, that $a\in I_X$ and $b\in I_Y$ are distinct. Shiftedness gives $e_n\in E(H_a)$ and $e_k\in E(H_b)$. Relabel the colors so that $a=kn$ and $b=(k-1)n+k$. For $i\in[k]$, define
\[
M_i=\{e^{(i)}_1,\ldots,e^{(i)}_n\},\qquad
e_j^{(i)}=
\begin{cases}
\{j,n+i-j\},&1\le j<i,\\
\{j,2n+i-j\},&i\le j\le n.
\end{cases}
\]

By Claim~\ref{claim:min-degree}, every $H_t$ has degree at least $k-1$ at both $n$ and $2n$. Since these are the last vertices in their respective orders, Lemma~\ref{lem:ferrers} shows that every $H_t$ contains
\[
U=\{uv:u\in[1,k-1],\ v\in Y\}
\cup
\{uv:u\in X,\ v\in[n+1,n+k-1]\}.
\]
We claim that, for every $t\in[kn]$,
\[
\bigl(E(M_1)\cup\cdots\cup E(M_k)\bigr)\setminus\{e_k,e_n\}
\subseteq E(H_t).
\tag{3.1}
\]
To prove this, write $e_j^{(i)}=\{j,n+y\}$ when $j\ge i$, where $y=n+i-j$. If $j<i$, then $j\le k-1$, so $e_j^{(i)}\in U$. If $j\ge i$ and either $j\le k-1$ or $y\le k-1$, then $e_j^{(i)}\in U$ as well.

It remains to consider $j\ge i$ with $j,y\ge k$. If $i=k$, then $e_j^{(k)}=e_j$. Claim~\ref{claim3.4.1d} gives $e_j\in E(H_t)$ for $k<j<n$; the two remaining possibilities are $e_k$ and $e_n$.

Suppose that $i<k$. If $j\ge k+1$, then $j\le n+i-k\le n-1$. Claim~\ref{claim3.4.1d} gives $e_j=\{j,2n+k-j\}\in E(H_t)$. Since $n+y=2n+i-j<2n+k-j$, Lemma~\ref{lem:ferrers} gives $e_j^{(i)}\in E(H_t)$. If $j=k$ and $k\le n-2$, Claim~\ref{claim3.4.1d} gives $e_{k+1}=\{k+1,2n-1\}\in E(H_t)$, and Lemma~\ref{lem:ferrers} gives $e_k^{(i)}\in E(H_t)$. If $k=n-1$, the condition $y=i+1\ge k$, together with $i<k$, forces $i=k-1$. In this case Claim~\ref{claim:corner} gives $e_k^{(i)}=\{n-1,2n-1\}\in E(H_t)$. This proves (3.1).

For each $e_j^{(i)}=\{j,n+y\}\in M_i$, we have $i\equiv j+y\pmod n$. As $j$ runs through $[n]$, so does $y$; hence $M_i$ is a perfect matching. If an edge belongs to both $M_i$ and $M_{i'}$, then $i\equiv i'\pmod n$, and therefore $i=i'$, since $1\le i,i'\le k<n$. Thus $M_1,\ldots,M_k$ are pairwise edge-disjoint.

Color each edge $e_j^{(i)}$ with $(i-1)n+j$. The two edges excluded from (3.1) have the required colors:
\[
e_k^{(k)}=e_k\in E(H_{(k-1)n+k}),\qquad
e_n^{(k)}=e_n\in E(H_{kn}).
\]
These colors are distinct, and every other edge belongs to every member of the collection. Hence $M_1\cup\cdots\cup M_k$ is a rainbow $k$-factor, a contradiction.
\end{proof}

Suppose that both $I_X$ and $I_Y$ are nonempty. Claim~\ref{claim:no-cross} then gives $I_X=I_Y=\{r\}$ for some index $r$. For $i\ne r$, Claim~\ref{claim:min-degree} gives $d_{H_i}(n)=d_{H_i}(2n)=k-1$. Shiftedness places every $H_i$ inside the same labeled copy of $A_{n,k}$ centered at $n$, with neighborhood $[n+1,n+k-1]$ at its deficient vertex. This inclusion is proper, since the containing graph has degree $n-1$ at $2n$, whereas $d_{H_i}(2n)=k-1<n-1$. Lemma~\ref{lemma6b} gives $q(H_i)<q(A_{n,k})$, a contradiction. Thus at least one of $I_X,I_Y$ is empty.

If $I_X=\emptyset$, then $d_{H_i}(n)=k-1$ for every $i$, by Claim~\ref{claim:min-degree}. Shiftedness places every $H_i$ inside the same labeled copy of $A_{n,k}$ centered at $n$. Since $q(H_i)\ge q(A_{n,k})$, Lemma~\ref{lemma6b} forces $H_i=A_{n,k}$ for every $i$. The case $I_Y=\emptyset$ is symmetric, with center $2n$.
\end{proof}

\section{Proofs of the main results}

\begin{proof}[Proof of Theorem~\ref{Thm1b}]
Suppose first that $k=n$ and $m=n^2$. Every spanning $n$-regular bipartite graph on $(X,Y)$ is $K_{n,n}$, so a rainbow $n$-factor must be $K_{n,n}$. Put $M=n^2$.

If $G_i\ne K_{n,n}$, choose an edge $e_i\notin E(G_i)$. Then $G_i$ is a spanning subgraph of $K_{n,n}-e_i\cong A_{n,n}$. By Lemmas~\ref{lemma6b} and~\ref{lem:threshold},
\[
\theta_{n,n}=q(A_{n,n})\le q(G_i)
\le q(K_{n,n}-e_i)=\theta_{n,n}.
\]
Equality holds throughout. Since $K_{n,n}-e_i$ is connected, the strict part of Lemma~\ref{lemma6b} gives $G_i=K_{n,n}-e_i$. Thus every member is either $K_{n,n}$ or $K_{n,n}$ with one edge deleted.

Consider the incidence graph $\Gamma$ between the $M$ colors and the $M$ edges of $K_{n,n}$, joining a color to every edge it contains. Each color has at least $M-1$ neighbors. Hence Hall's condition holds for every nonempty proper set $S$ of colors, since $|N_\Gamma(S)|\ge M-1\ge|S|$. For the full set of colors, Hall's condition is equivalent to $\bigcup_{i=1}^M E(G_i)=E(K_{n,n})$. This fails precisely when every member omits the same edge. In that case all members are the same labeled copy of $A_{n,n}$, and no rainbow $n$-factor exists. This proves the theorem when $k=n$ and $m=n^2$.

Now suppose that $k=n$ and $m>n^2$, and that ${\cal G}$ has no rainbow $n$-factor. Every subcollection of $n^2$ members also has no rainbow $n$-factor. By the case just proved, each such subcollection consists of one labeled copy of $A_{n,n}$. Any two indices lie in a common subcollection of this size, so all $m$ members are the same labeled copy.

We may therefore assume that $2\le k<n$. First let $m=kn$, and suppose that ${\cal G}=\{G_1,\ldots,G_{kn}\}$ has no rainbow $k$-factor. Fix orders on $X$ and $Y$, and apply common compressions until the resulting collection ${\cal H}=\{H_1,\ldots,H_{kn}\}$ is shifted. By Lemmas~\ref{lemma4b} and~\ref{lemma1b}, ${\cal H}$ has no rainbow $k$-factor and
\[
q(H_i)\ge q(G_i)\ge q(A_{n,k})
\qquad (i\in[kn]).
\]
Lemma~\ref{lem:shifted-extremal} shows that all members of ${\cal H}$ are the same labeled copy of $A_{n,k}$. It follows that $q(H_i)=q(G_i)=q(A_{n,k})$ for every $i$. Lemma~\ref{lem:backward-rigidity} gives $G_i\cong A_{n,k}$ for every $i$. Lemma~\ref{lem:distinct-extremal} then shows that all the $G_i$ are equal as labeled graphs; otherwise, ${\cal G}$ would have a rainbow $k$-factor. Conversely, if all members are the same labeled copy of $A_{n,k}$, its deficient vertex has degree $k-1$, so no rainbow $k$-factor exists.

Finally, let $m>kn$, and suppose that ${\cal G}$ has no rainbow $k$-factor. Every subcollection of $kn$ indexed members has no rainbow $k$-factor and hence, by the case $m=kn$, consists of one labeled copy of $A_{n,k}$. Any two indices belong to a common such subcollection. Therefore all $m$ members are the same labeled copy of $A_{n,k}$, as required.
\end{proof}

\begin{proof}[Proof of Theorem~\ref{thm:level}]
If $q_{tn}^{\downarrow}({\cal G})>\theta_{n,t}$, at least $tn$ members have $Q$-index greater than $\theta_{n,t}$. Theorem~\ref{Thm1b}, applied to these members, gives a rainbow $t$-factor, since its exceptional collection has $Q$-index exactly $\theta_{n,t}$. This contradicts the hypothesis. Hence $q_{tn}^{\downarrow}({\cal G})\le\theta_{n,t}$.

Suppose next that equality holds, and let $I=\{i\in[m]:q(G_i)\ge\theta_{n,t}\}$. Then $|I|\ge tn$. Every $tn$-member subcollection indexed by $I$ has no rainbow $t$-factor. Theorem~\ref{Thm1b} therefore forces all its members to be one labeled copy of $A_{n,t}$. Any two indices in $I$ lie in a common $tn$-member subcollection. Hence there is a labeled copy $H$ of $A_{n,t}$ such that $G_i=H$ for every $i\in I$.

We show that $G_j\subseteq H$ for every $j\notin I$. Otherwise, $G_j$ contains an edge $e=cv\notin E(H)$, where $c$ is the deficient vertex of $H$. Put $S=N_H(c)$, so $|S|=t-1$. The $t$ edges in $\{cs:s\in S\}\cup\{cv\}$ are incident with $c$, and hence lie in distinct matchings of a fixed $1$-factorization of $K_{n,n}$. Let $F$ be the union of these matchings. The only edges of $F$ incident with $c$ are the selected $t$ edges; all but $e=cv$ belong to $H$. Every other edge of $F$ avoids $c$, and therefore also belongs to $H$. Thus $F-e\subseteq H$, and $F$ is a $t$-factor of $H+e$. Assign color $j$ to $e$, and assign distinct indices from $I$ to the other $tn-1$ edges. This is possible because $|I|\ge tn$ and every graph indexed by $I$ is $H$. We obtain a rainbow $t$-factor, a contradiction. Consequently, every member of ${\cal G}$ is a spanning subgraph of $H$.

Conversely, suppose that every $G_i$ is a spanning subgraph of a labeled copy $H\cong A_{n,t}$, and that at least $tn$ members equal $H$. By Lemmas~\ref{lemma6b} and~\ref{lem:threshold}, $q(G_i)\le q(H)=\theta_{n,t}$ for every $i$, with equality for at least $tn$ indices. Hence $q_{tn}^{\downarrow}({\cal G})=\theta_{n,t}$. Since every edge of every member belongs to $H$, and $H$ has a vertex of degree $t-1$, the collection has no rainbow $t$-factor.

The $t-1$ edges of $H$ incident with its deficient vertex lie in distinct members of a fixed $1$-factorization of $K_{n,n}$. The union of the corresponding $t-1$ perfect matchings is a $(t-1)$-factor of $H$, since every other edge in these matchings avoids the deficient vertex and hence belongs to $H$. There are at least $tn\ge(t-1)n$ members equal to $H$, so this factor can be assigned distinct colors. Thus $\operatorname{rf}({\cal G})=t-1$.
\end{proof}

\begin{proof}[Proof of Theorem~\ref{thm:rfnumber}]
If $T=1$, then $\operatorname{rf}({\cal G})\ge0=T-1$. Suppose that $T\ge2$. By the definition of $T({\cal G})$, we have $Tn\le m$ and $q_{Tn}^{\downarrow}({\cal G})\ge\theta_{n,T}$. If ${\cal G}$ has no rainbow $T$-factor, Theorem~\ref{thm:level} gives the stated extremal structure and $\operatorname{rf}({\cal G})=T-1$. Otherwise, ${\cal G}$ has a rainbow $T$-factor, so $\operatorname{rf}({\cal G})\ge T$. In either case, $\operatorname{rf}({\cal G})\ge T-1$.

If $\operatorname{rf}({\cal G})=T-1$, then no rainbow $T$-factor exists, and the preceding argument gives the stated structure. Conversely, suppose that every member is a spanning subgraph of one labeled copy $H$ of $A_{n,T}$, and that at least $Tn$ members equal $H$. The deficient vertex of $H$ has degree $T-1$, so no rainbow $T$-factor exists. Lemmas~\ref{lemma6b} and~\ref{lem:threshold} give $q(G_i)\le\theta_{n,T}$ for every $i$, with equality for at least $Tn$ indices. Thus $q_{Tn}^{\downarrow}({\cal G})=\theta_{n,T}$, and Theorem~\ref{thm:level} gives $\operatorname{rf}({\cal G})=T-1$.
\end{proof}

\begin{proof}[Proof of Corollary~\ref{cor:single}]
The assertion is immediate if $T_G=1$. Suppose that $T_G\ge2$, and apply Theorem~\ref{Thm1b} to $T_Gn$ indexed copies of $G$. A rainbow $T_G$-factor in this collection exists if and only if $G$ has a $T_G$-factor, since such a factor has exactly $T_Gn$ edges and can be assigned bijectively to the $T_Gn$ indices. Theorem~\ref{Thm1b} therefore gives either $\operatorname{fac}(G)\ge T_G$ or $G\cong A_{n,T_G}$. In the latter case, the deficient vertex excludes a $T_G$-factor, while the fixed $1$-factorization gives a $(T_G-1)$-factor. Thus equality holds precisely when $G\cong A_{n,T_G}$.
\end{proof}

\begin{proof}[Proof of Corollary~\ref{cor:fixedk}]
Apply Theorem~\ref{Thm1b} to $kn$ indexed copies of $G$. If $q(G)>\theta_{n,k}$, the exceptional case in that theorem is impossible, and $G$ has a $k$-factor, contrary to the hypothesis. Hence $q(G)\le\theta_{n,k}$. If equality holds, Theorem~\ref{Thm1b} and the absence of a $k$-factor imply $G\cong A_{n,k}$. Conversely, Lemma~\ref{lem:threshold} gives $q(A_{n,k})=\theta_{n,k}$, and the deficient vertex of $A_{n,k}$ excludes a $k$-factor.
\end{proof}

\section{Conclusions}
The graph $A_{n,k}$ is the extremal obstruction in Theorem~\ref{Thm1b}. Equality in Theorem~\ref{thm:level} requires at least $tn$ members to equal one labeled copy of $A_{n,t}$; every other member may be a proper spanning subgraph of that copy.

It is natural to seek an extension to unbalanced bipartite graphs. Let $a<b$, and let $(X,Y)$ be a bipartition with $|X|=a$ and $|Y|=b$. Such a graph has no spanning regular subgraph of positive degree. The corresponding notion is an $(r,s)$-biregular factor, with degree $r$ at every vertex of $X$ and degree $s$ at every vertex of $Y$; necessarily $ra=sb$. Sharp $Q$-spectral conditions for rainbow $(r,s)$-biregular factors, together with a characterization of the corresponding extremal Ferrers graphs, remain to be determined.

\section*{Data availability}
No data were used in this work.

\section*{Declaration of conflicts of interest}
The authors declare that they have no competing interests.

\end{document}